\documentclass[11pt,a4paper]{amsart}
\usepackage[english]{babel}
\usepackage{amsmath}
\usepackage{amsfonts}
\usepackage{amssymb}
\usepackage{amsthm}
\usepackage{enumerate}
\usepackage{graphicx}
\usepackage{stmaryrd}
\usepackage[dvipsnames]{xcolor}
\usepackage[colorlinks=true,linkcolor=teal,citecolor=purple]{hyperref}
\usepackage[noabbrev,capitalize,nameinlink]{cleveref}
\usepackage{bbm}
\usepackage{mathtools}
\usepackage{mathrsfs}
\usepackage{esint}
\usepackage{cases}
\usepackage{microtype}
\usepackage{comment}
\usepackage{float}
\usepackage{tikz}
\usetikzlibrary{arrows.meta,arrows}

\usepackage[toc]{appendix}
\usepackage[left=1.7cm,right=1.7cm,top=2cm,bottom=2cm]{geometry}

\theoremstyle{plain}
\newtheorem{teo}{Theorem}[section]

\newtheorem{lem}[teo]{Lemma}

\theoremstyle{definition}

\theoremstyle{remark}
\newtheorem{rem}[teo]{Remark}
\crefname{theorem}{teo}{Theorems}
\crefname{lemma}{Lemma}{Lemmas}
\crefname{proposition}{Proposition}{Propositions}
\crefname{corollary}{Corollary}{Corollaries}
\crefname{definition}{Definition}{Definitions}
\crefname{remark}{Remark}{Remarks}
\crefname{example}{Example}{Examples}

\numberwithin{equation}{section}

\newcommand{\R}{\mathbb{R}}

\newcommand{\ve}{\varepsilon}

\newcommand{\ceq}{\coloneqq}
\newcommand{\sph}{\mathbb{S}^{n-1}}

\newcommand{\diam}{\operatorname{diam}}

\DeclarePairedDelimiter{\abs}{\lvert}{\rvert}


\title{Diameter rigidity and sharp regularity threshold for Riemannian metrics}


\thanks{The authors are members of the Istituto Nazionale di Alta Matematica (INdAM), Gruppo Nazionale per l'Analisi Matematica, la Probabilità e le loro Applicazioni (GNAMPA). M.~D.~M.~acknowledges the support of the Swiss National Science Foundation (SNSF) Starting Grant \emph{Challenges and Breakthroughs in the Mathematics of Plasmas}, TMSGI2\textunderscore226018 and of the Fondazione Ing.~Aldo Gini. G.~S.~is supported by the University of Padova, and received funding through INdAM-GNAMPA 2026 Project \emph{Variational, Geometric, and Analytic Perspectives on Regularity}, CUP E53C25002010001}

\begin{document}

\begin{abstract}
For radial conformal metrics on $\mathbb R^n$, with $n\geq 2$, we prove that $C^{1,\alpha}$ regularity, for any $\alpha\in(0,1]$, ensures that sufficiently small balls have diameter equal to twice their radius, locally uniformly in the center. We then construct two complete Riemannian metrics on $\mathbb R^2$ for which the diameter of every ball centered at the origin is strictly less than twice its radius. The first is a radial conformal metric of class $C^1$, but not of class $C^{1,\alpha}$ for any $\alpha\in(0,1]$. The second is non-radial and is of class $C^{1,\alpha}$ for every $\alpha\in(0,1)$, showing that the $C^{1,1}$ regularity threshold is sharp in the general Riemannian setting.
\end{abstract}

\author{Marco Di Marco}
\address[M.~Di Marco]{ETH Z\"urich, Department of Mathematics, R\"amistrasse 101, 8092 Z\"urich, Switzerland.}
\email{mdimarco@ethz.ch}

\author{Gianluca Somma}
\address[G.~Somma]{Dipartimento di Matematica ``T.~Levi-Civita'', Università di Padova, via Trieste 63, 35121 Padova, Italy.}
\email{gianluca.somma@phd.unipd.it}

\maketitle

\section{Introduction}
Every metric ball satisfies the upper bound $\diam B(p,r)\leq 2r$. A natural question is whether this bound is attained, at least at small scales. While this is the case in smooth Riemannian geometry, its validity under weaker regularity assumptions is a more delicate issue.

In geodesic spaces, this question is closely related to the existence of length-minimizing geodesic segments passing through the center. At low regularity, the relation between length-minimizing curves and solutions of the geodesic equation becomes more subtle; see, e.g., \cite{SamannSteinbauer}.

The diameter of small balls also plays an important role in the study of hypersurface measure in sub-Riemannian geometry. In this context, S.~Don and V.~Magnani~\cite[Theorem~1.3]{donmagnani} proved that near every regular point
of a smooth sub-Riemannian manifold
\[
  \lim_{r\to 0}\frac{\diam B(p,r)}{2r}=1
\]
locally uniformly in the center $p$. In joint work with D.~Vittone~\cite{diametri}, we extended this asymptotic formula to continuous Carnot-Carathéodory structures and proved that, for $C^{1,1}$ sub-Riemannian structures, the exact identity $\diam B(p,r)=2r$ holds for all sufficiently small $r$, locally uniformly in $p$. Both results hold without a bracket-generating assumption.

The question of whether the exact diameter identity may fail in geodesic length spaces was also explicitly raised by R.~W.~Montgomery in his review \cite{Montgomery_review} of \cite{diametri}, where he pointed out the lack of examples of such spaces and suggested that finding them would be interesting.

A natural follow-up question is whether the $C^{1,1}$ regularity assumption for the exact diameter identity is sharp. We address this question in the Riemannian setting. Precisely, we consider radial conformal metrics on $\R^n$ with $n \geq 2$, that is, metrics of the form
\[
g_\varphi=\varphi^2g_E, \qquad \varphi(x) =\bar\varphi (|x|)>0,
\]
where $g_E$ denotes the standard Euclidean metric. In this class, as the following result shows, the regularity can be lowered to the H\"older class $C^{1,\alpha}$ for every $\alpha \in (0,1]$.

\begin{teo}\label{teo_introholder}
Let $n \geq 2$ and $\alpha \in(0,1]$. Let $g_\varphi$ be a radial conformal Riemannian metric on $\R^n$ of class $C^{1,\alpha}(\R^n)$ induced by a $C^{1,\alpha}$ function $\varphi$. Then, for every $p_0\in\R^n$, there exist an open neighborhood $U$ of $p_0$ and $r_0>0$ such that
\[
 \diam_{d_{g_\varphi}}\!(B_{d_{g_\varphi}}\!(p,r))=2r
 \qquad\text{for every $0<r<r_0$, $p \in U$.}
\]
\end{teo}
We restrict to $n \geq 2$ since, as observed in \Cref{rem_1dim}, in the one dimensional case, the continuity of the metric alone suffices to ensure the exact diameter identity locally uniformly in the center.

Let us sketch the proof\footnote{Actually, the proof of the slightly stronger \Cref{teo_holderrad}, of which \Cref{teo_introholder} is an immediate consequence.} of \Cref{teo_introholder}. It suffices to find minimizing segments of uniformly positive length centered at each point of a neighborhood of $p_0$. Away from the origin, this follows immediately from the fact that segments contained in a single ray minimize length, even when $\varphi$ is merely continuous. The key point is to show that sufficiently short segments through the origin are also minimizing. To this end, in the same spirit of the proof of \cite[Theorem~1.1]{diametri}, we use a calibration argument. For each unit vector $\mathfrak e$, we construct a function $u_{\mathfrak e}$ satisfying
\[
    |\nabla u_{\mathfrak e}|\leq \varphi \, \text{ in } U,
    \qquad
    \nabla u_{\mathfrak e}=\varphi \mathfrak e \, \text{ on } U\cap\R\mathfrak e,
\]
where $U$ is a neighborhood of the origin independent of $\mathfrak e$. Thus, every curve in $U$ joining $x$ to $y$ has length at least $|u_{\mathfrak e}(x)-u_{\mathfrak e}(y)|$, with equality for segments contained in $\R\mathfrak e$. Since curves leaving $U$ cannot shorten segments sufficiently close to the origin, the conclusion follows. The crucial ingredient in the construction of the calibration is the estimate
\[
    \frac{|\bar\varphi'(s)|}{s}\leq Cs^{\alpha-1},
\]
whose right-hand side is integrable at zero for every $\alpha>0$. Under the sole assumption that $\varphi$ is of class $C^1$, this integrability may fail, and so may the exact diameter identity. Our first counterexample exploits precisely this possibility.

\begin{teo}\label{teo_introcontrc1}
There exists a complete radial conformal Riemannian metric $g$ on $\R^2$ of class $C^1(\R^2)$ such that one has
\[
 \diam_{d_g}(B_{d_g}(0,r))<2r  \qquad\text{for every } r>0.
\]
\end{teo}
We choose $\bar\varphi\in C^1([0,+\infty))$ such that $1/2\leq \bar\varphi \leq 1$ and
\[
    \bar\varphi(t)=1-\frac{t}{\ln(e/t)}
    \qquad\text{for sufficiently small }t>0.
\]
Fix $R>0$ sufficiently small and let $p,q \in \partial B_E(0,R)$. Although the radial segments $[p,0]$ and $[0,q]$ are individually length-minimizing, we show that their concatenation can be shortened by joining $p$ to $q$ through a suitable point $P_\eta$ arbitrarily close to the origin.

Can the same phenomenon occur for a Riemannian metric of class $C^{1,\alpha}$ for some $\alpha \in (0,1)$? In view of \Cref{teo_introholder}, any such counterexample must lie outside the radial conformal class. The following result answers this question in the affirmative simultaneously for all $\alpha \in (0,1)$, thus showing that the $C^{1,1}$ regularity assumption in \cite[Theorem 1.1]{diametri} is sharp, even for complete Riemannian metrics on the plane.

\begin{teo}\label{teo_intro}
    There exists a complete Riemannian metric $g$ on $\R^2$ such that
    \begin{itemize}
        \item $g \in C^{1,\alpha}(\R^2)$ for every $0<\alpha<1$,
        \item $g \not \in C^{1,1}(\R^2)$,
        \item for every $r>0$, one has
        \begin{equation}\label{eq_diamintro}
        \diam_{d_g}(B_{d_g}(0,r))<2r.
        \end{equation}
    \end{itemize}
\end{teo}

In the proof of \Cref{teo_introcontrc1}, we shortened the concatenation of two minimizing radial segments.
The idea behind the proof of \Cref{teo_intro} is to shorten one of the two branches of a geodesic through the origin. Starting from the Euclidean metric $g_0=g_E$, we construct a sequence of smooth complete metrics $g_k$ by successive perturbations supported on pairwise disjoint annuli shrinking to the origin. Let us describe the $k$-th step of the construction. We choose $\rho>0$ sufficiently small so that $g_{k-1}$ coincides with the Euclidean metric on the disk $\{r\leq 4\rho\}$. We then define $g_k$ by leaving $g_{k-1}$ unchanged outside this disk and setting, inside it,
\[
    g_k=\left(1+\ve\chi\left(\frac{r}{\rho}\right)
    \beta(N\theta)\right)dr^2+r^2d\theta^2,
\]
where $\ve>0$, $N$ is a positive odd integer and $\chi,\beta$ are suitable smooth cutoff functions, with $\chi$ supported in $[1,4]$ and $\beta$ being $2\pi$-periodic. Thus, $g_k$ differs from $g_{k-1}$ only on the annulus $\{\rho \leq r\leq 4\rho\}$. Suppose that the $d_{g_k}$-ball of radius $8\rho$ centered at the origin has diameter $16\rho$. Since $g_k$ is smooth and complete, there exists a minimizing geodesic of length $16\rho$ with midpoint at the origin. By suitably choosing $\beta$ and exploiting the fact that $N$ is odd, we deduce from
the geodesic equations and uniqueness that one of the two branches coincides, up to radius $3\rho$, with a radial segment along which $\beta(N\theta)=1$. We then show that, whenever $N^2\ve$ is sufficiently large, the portion of this segment between radii $2\rho$ and $3\rho$ can be shortened by following, for part of the way, a nearby ray along which $\beta(N\theta)=0$, contradicting minimality (\Cref{lem_singolaG}). The crucial observation is that $N^2\ve$ can be made arbitrarily large while keeping $\ve$ arbitrarily small. This allows us to preserve all the strict diameter inequalities obtained at previous steps when passing to the limit. Since the corresponding radii tend to zero, \Cref{lem_aux} yields~\eqref{eq_diamintro} for every $r>0$. The limiting metric is uniformly equivalent to the Euclidean one and hence complete. Finally, a suitable choice of $\ve$ and $N$ at each step ensures that its first
derivatives are log-Lipschitz, but fail to be Lipschitz in any neighborhood of the origin.

\medskip

\textbf{Acknowledgments.} The authors warmly thank D.~Vittone for many helpful and fruitful discussions. They are also grateful to R.~W.~Montgomery for the encouragement they drew from his review \cite{Montgomery_review}. M.~D.~M.~also thanks P.~Pansu, who served as a referee for his doctoral thesis, for his encouraging remarks on the diameter estimates in \cite{diametri}.

\medskip

\textbf{Statement of AI use.} The authors began working on the topics of the present paper shortly after the preprint of \cite{diametri} appeared, without using AI tools and proving \Cref{teo_introholder} and \Cref{teo_introcontrc1}. The strategy used to prove \Cref{teo_intro} was suggested during a series of interactions with ChatGPT (GPT-6 Astra and GPT-6.2 Astra). The authors subsequently developed the argument and independently checked and verified all the mathematical details. The authors take full responsibility for the results and the final manuscript.

\section{Notation and preliminary results}

    A Riemannian metric $g$ on $\R^n$ assigns to each point $x \in \R^n$ an inner product $g_x$ on $T_x \R^n$. Throughout this paper, the regularity of a metric is understood locally in Cartesian coordinates. For continuous $g$ and an absolutely continuous curve $\gamma:[a,b] \to \R^n$, we denote its length by
\[
L_g(\gamma) \ceq \int_a^b \sqrt{g_{\gamma(t)}(\dot\gamma(t),\dot\gamma(t))} \,dt.
\]
The induced distance by $g$ is defined by
    \begin{equation*}
    d_g(p,q) \ceq \inf \, \{L_g(\gamma) : \gamma : [a,b] \to \R^n \text{ is absolutely continuous}, \, \gamma(a)=p, \, \gamma(b)=q\}.
    \end{equation*}
    We say that $g$ is complete if every $d_g$-Cauchy sequence converges in $(\R^n,d_g)$. We denote by $B_{d_g}(p,r)$ the open ball of center $p \in \R^n$ and radius $r>0$ with respect to the distance $d_g$ and by $\overline{B_{d_g}(p,r)}$ its topological closure, which, in turn, coincides with the closed ball. Furthermore, we denote the diameter of $A \subseteq \R^n$ with respect to $d_g$ by
\[
\diam_{d_g}(A) \ceq \sup_{x,y \in A} d_g(x,y).
\]
The following monotonicity property is an easy consequence of \cite[Proposition 4.2]{Ishiki} and the fact that $\diam_{d_g}\!\left(\overline{B_{d_g}(p,r)}\right)=\diam_{d_g}(B_{d_g}(p,r))$.

\begin{lem}\label{lem_aux}
Let $g$ be a continuous Riemannian metric on $\R^n$. Let $d_g$ be the induced distance. For $p \in \R^n$ and $r>0$, set
\[
D_p(r)\ceq \diam_{d_g}\!\left(\overline{B_{d_g}(p,r)}\right),
\qquad
e_p(r)\ceq 2r-D_p(r).
\]
Then $e_p$ is nondecreasing. The same conclusion holds if $D_p(r)$ is defined using open balls.
\end{lem}

\section{Diameter rigidity and sharpness for radial conformal metrics}
In this section, we prove \Cref{teo_introholder} and \Cref{teo_introcontrc1}. Before doing so, we need some preliminary notation and remarks on radial conformal metrics, that are collected in \Cref{subsec_rcm}.

 \subsection{Radial conformal metrics}\label{subsec_rcm}

Let $\bar\varphi:[0,+\infty)\to(0,+\infty)$ be continuous.
We consider the Riemannian metric
\[
    g_\varphi\ceq \varphi^2 g_E, \qquad \varphi(x) \ceq \bar\varphi(|x|)  \qquad \text{for every $x\in\R^n$,}
\]
where $g_E$ denotes the standard Euclidean metric on $\R^n$. We write $B_E(p,r)$ for the Euclidean open ball of radius $r$ centered at $p$. For brevity, set $d_\varphi \ceq d_{g_\varphi}$ and $L_\varphi \ceq L_{g_\varphi}$. Thus, for every absolutely continuous curve $\gamma:[a,b]\to\R^n$, we have
\[
    L_\varphi(\gamma)
    =\int_a^b \sqrt{(g_\varphi)_{\gamma(s)}(\dot\gamma(s),\dot\gamma(s))} \,ds
    =\int_a^b \bar\varphi(|\gamma(s)|)|\dot\gamma(s)| \,ds.
\]
We first observe that every radial segment is length-minimizing. Indeed, set
\[
    \Phi(R)\ceq\int_0^R \bar\varphi(s)\,ds \qquad \text{for every $R\geq 0$.}
\]
For $\gamma$ as above, the function $\kappa \ceq|\gamma|$ is absolutely continuous and satisfies $|\dot\kappa|\leq|\dot\gamma|$ almost everywhere. It follows that
\begin{equation}\label{eq_LD}
    L_\varphi(\gamma)
    \geq\int_a^b \bar\varphi(\kappa(s))|\dot\kappa(s)|\,ds
    \geq\abs*{\int_a^b (\Phi\circ\kappa)'(s)\,ds}
    =\abs*{\Phi(|\gamma(b)|)-\Phi(|\gamma(a)|)}.
\end{equation}
For $\mathfrak e\in\sph$ and $0\leq s\leq t$, the segment $\tau\mapsto\tau\mathfrak e$, $\tau\in[s,t]$, has length $\Phi(t)-\Phi(s)$
and thus attains equality in~\eqref{eq_LD}. Consequently,
\begin{equation}\label{eq_raggio}
    d_\varphi(s\mathfrak e,t\mathfrak e)=\abs{\Phi(t)-\Phi(s)}
    \qquad\text{for every $\mathfrak e\in\sph$ and $s,t\geq 0$.}
\end{equation}
In particular, $d_\varphi(0,x)=\Phi(|x|)$ for every $x\in\R^n$. Since $\Phi$ is strictly increasing, we obtain
\begin{equation*}
    B_{d_\varphi}(0,\Phi(R))=B_E(0,R)\qquad\text{for every $R>0$.}
\end{equation*}
We recall that, if $\bar\varphi$ is of class $C^1$ and $\bar\varphi'(0)=0$, then $\varphi$ is of class $C^1$ on $\R^n$. Indeed,
\[
\varphi(x)-\varphi(0)=\bar\varphi(|x|)-\bar\varphi(0)=o(|x|) \qquad \text{as $x\to 0$,}
\]
so $\varphi$ is differentiable in $0$ and $\nabla \varphi(0)=0$. Moreover,
\begin{equation}\label{eq_gradiente}
    \nabla \varphi(x)=\bar\varphi'(|x|)\frac{x}{|x|}\quad\text{for $x\ne0$},
    \qquad \lim_{x\to 0}\nabla \varphi(x)=0=\nabla \varphi(0).
\end{equation}

\subsection{Diameter rigidity}
We are now ready to prove a stronger version of \Cref{teo_introholder}, that is, \Cref{teo_holderrad} below. We start with the following preliminary observation.

\begin{rem} \label{rem_1dim}
In the one dimensional case, every continuous Riemannian metric $g$ satisfies the exact diameter identity locally uniformly in the center. Indeed, $d_g$-balls are intervals and every ball of radius $r$ that is bounded in the usual topology of $\R$ has diameter $2r$. Moreover, balls centered in a compact set are bounded for sufficiently small radii, uniformly in the center. Finally, if $g$ is complete, every $d_g$-ball is bounded, so that the identity holds for every center and every radius.
\end{rem}

In view of \Cref{rem_1dim}, from now on we can reduce to the case $n \geq 2$. This also explains why the counterexamples in \Cref{subsec_c1} and \Cref{sec_c1a} are constructed in the plane.

\begin{teo}\label{teo_holderrad}
Let $n \geq 2$. Then, for every $p_0\in\R^n\setminus\{0\}$, there exist an open neighborhood $U$ of $p_0$ and $r_0>0$ such that
\begin{equation}\label{eq_diam2r}
 \diam_{d_\varphi}(B_{d_\varphi}(p,r))=2r
 \qquad\text{for every $0<r<r_0$, $p \in U$.}
\end{equation}
Assume, in addition, that $\bar\varphi$ is of class $C^1$ and that, for some $C>0$ and $\alpha\in(0,1]$,
\begin{equation}\label{eq_abar}
|\bar\varphi'(\rho)|\le C\rho^\alpha \qquad \text{for every sufficiently small }\rho>0.
\end{equation}
Then the above conclusion holds for every $p_0\in\R^n$.
\end{teo}

\begin{proof}
Fix $p_0\in\R^n\setminus\{0\}$ and set $R_0 \ceq |p_0|$.
Since
\[
m(R) \ceq \min\{\Phi(R),\Phi(2R)-\Phi(R)\}
\]
is positive and continuous on $(0,+\infty)$, we have
\[
r_0 \ceq \min_{R\in[R_0/2,\,3R_0/2]}m(R)>0.
\]
Set $U \ceq B_E(p_0,R_0/2)$. Fix $p \in U$. Write $p=R  \mathfrak e\ne0$ for some $R>0$ and $\mathfrak e\in\sph$ and let $0<s<r<r_0$. Since $r_0 \leq m(R)$, we get
\[
 0<\Phi(R)-s<\Phi(R)+s<\Phi(2R).
\]
Since $\Phi$ is continuous and strictly increasing, there exist unique $R_+,R_-\in(0,2R)$ such that $\Phi(R_\pm)=\Phi(R)\pm s$. By \eqref{eq_raggio}, the points $x_\pm\ceq R_\pm \mathfrak e$ satisfy
\[
\begin{split}
    d_\varphi(p,x_\pm)&=|\Phi(R_\pm)-\Phi(R)|=s<r,\\
    d_\varphi(x_-,x_+)&=\Phi(R_+)-\Phi(R_-)=(\Phi(R)+s)-(\Phi(R)-s)=2s.
\end{split}
\]
Since $x_\pm\in B_{d_\varphi}(p,r)$, letting $s\to r$ gives $\diam_{d_\varphi}(B_{d_\varphi}(p,r))\ge2r$. The opposite inequality follows from the triangle inequality. This proves the first assertion.\\
We next show that sufficiently short segments centered at the origin are length-minimizing under the assumption \eqref{eq_abar}. Fix $ \mathfrak e \in\sph$, write $x=t \mathfrak e+z$ with $z\in \mathfrak e^\perp$ and set
\[
 u_{\mathfrak e}(t \mathfrak e+z)\ceq \int_0^t \varphi(s \mathfrak e+z) \,ds - t|z|^2,
 \qquad \rho_s\ceq \sqrt{s^2+|z|^2}.
\]
Since $\bar\varphi'(0)=0$ by \eqref{eq_abar}, $\varphi$ is of class $C^1$ and we have
\[
\nabla_z \varphi(s \mathfrak e+z)=\bar\varphi'(\rho_s) \nabla_z \rho_s = \bar\varphi'(\rho_s) \frac{z}{\rho_s} \qquad \text{for $\rho_s>0$.}
\]
Moreover, $\partial_t u_{\mathfrak e}=\varphi(t \mathfrak e+z)-|z|^2$. Since $\rho_s\ge|s|$ and $\alpha\le1$, for $|x|$ sufficiently small we obtain
\[
\begin{split}
    |\nabla_z u_{\mathfrak e}| & =\abs*{\int_0^t\nabla_z \varphi(s \mathfrak e+z) \,ds-2tz}\\
    & \leq C|z|\int_0^{|t|}\rho_s^{\alpha-1} \,ds + 2|t| |z|\\
    & \leq |z|\left(C\int_0^{|t|}s^{\alpha-1} \,ds + 2|t|\right)\\
    & =|z|\left(\frac C\alpha |t|^\alpha+2|t|\right).
\end{split}
\]
Writing $f(t)\ceq \frac C\alpha |t|^\alpha+2|t|$, we obtain
\[
 |\nabla u_{\mathfrak e}|^2 \le (\varphi-|z|^2)^2+|z|^2f(t)^2=\varphi^2-2\varphi|z|^2+|z|^4+|z|^2f(t)^2
 =\varphi^2+|z|^2\left(|z|^2+f(t)^2-2\varphi\right).
\]
As the last factor tends to $-2\varphi(0)<0$ as $x \to 0$, we have proved that, $|\nabla u_{\mathfrak e}|\le \varphi$ in $B_E(0,\delta)$ for some $\delta>0$ independent of $\mathfrak e$. Choose $R>0$ such that $2\Phi(R)=\Phi(\delta)$ and let $\gamma:[0,1]\to\R^n$ be an absolutely continuous curve joining $-R \mathfrak e$ to $R \mathfrak e$. If $\gamma([0,1])\subseteq B_E(0,\delta)$, then
\[
 L_\varphi(\gamma)\ge\int_0^1\langle\nabla u_{\mathfrak e}(\gamma(s)),\dot\gamma(s)\rangle \,ds
 =u_{\mathfrak e}(R \mathfrak e)-u_{\mathfrak e}(-R \mathfrak e)=2\Phi(R).
\]
Otherwise, by \eqref{eq_LD}, each endpoint is at distance at least $\Phi(\delta)-\Phi(R)=\Phi(R)$ from $\partial B_E(0,\delta)$, whence $L_\varphi(\gamma)\ge2\Phi(R)$. Thus, since the segment $[-R \mathfrak e,R \mathfrak e]$ itself has length $2\Phi(R)$, it is length-minimizing. The same is then true for each of its subsegments. To conclude, let
$\eta\in(0,R)$ be such that $\Phi(\eta)=\Phi(R)/2$ and set $U \ceq B_E(0,\eta)$ and $ r_0 \ceq \Phi(R)/2$. Fix $p \in U$ and choose $\mathfrak e\in\sph$ such that $p=|p|\mathfrak e$. Then $p$ divides $[-R \mathfrak e,R \mathfrak e]$ into two segments of lengths $\Phi(R)\pm \Phi(|p|)>r_0$. Therefore, for $0<s<r<r_0$, we can take one point on each segment at distance $s$ from $p$. Their distance is $2s$, so \eqref{eq_diam2r} follows by letting $s \to r$.
\end{proof}

\subsection{A radial \texorpdfstring{$C^1$}{C1} counterexample} \label{subsec_c1}

We now prove \Cref{teo_introcontrc1}, that we restate for the reader's convenience.

\begin{teo}
There exists a positive $C^1$ radial function
$\varphi :\R^2\to(0,+\infty)$ such that the induced conformal radial
Riemannian metric $g_\varphi=\varphi^2g_E$ is complete and satisfies
\[
\diam_{d_\varphi}(B_{d_\varphi}(0,r))<2r
\qquad\text{for every }r>0.
\]
\end{teo}

\begin{proof}
Let $\bar\varphi:[0,+\infty)\to[1/2,1]$ be a $C^1$ function such that
$\bar\varphi(0)=1$ and
\begin{equation}  \label{eq_log}
 \bar\varphi(t)=1-\frac{t}{\ell(t)},\qquad \ell(t)\ceq \ln\left(\frac{e}{t}\right)
 \qquad\text{for sufficiently small }t>0.
\end{equation}
Clearly, since $1/2 \leq \varphi \leq 1$,
\[
\frac{1}{2} |x-y|\leq d_\varphi(x,y)\leq |x-y|
\qquad \text{for every $x,y\in\R^2$,}
\]
so $g_\varphi$ is complete. Notice that, for $t>0$ sufficiently small,
\[
 \bar\varphi'(t)=-\frac{\ell(t)-t\ell'(t)}{\ell(t)^2}
 =-\frac1{\ell(t)}-\frac1{\ell(t)^2}
 \xrightarrow[t \to 0]{}0.
\]
In particular, $\bar\varphi$ is decreasing near the origin and $\bar\varphi'(0)=0$. It follows from \eqref{eq_gradiente} that $\varphi$ is of class\footnote{Notice that \eqref{eq_abar} fails and that $g$ is not of class $C^{1,\alpha}$ for any $0<\alpha\le1$, since $|\bar\varphi'(t)|/t^\alpha\ge1/(t^\alpha\ell(t))\xrightarrow[t \to 0]{}+\infty$.} $C^1$ on $\R^2$. Fix $r>0$ and choose $R>0$ so small that $\Phi(R)<r$ and \eqref{eq_log} holds for every $t\in(0,R]$. Setting $K_R\ceq \overline {B_E(0,R)}$, we claim that
\begin{equation}\label{eq_claimstretto}
 d_\varphi(p,q)<2\Phi(R)\qquad\text{for every }p,q\in K_R.
\end{equation}
If at least one of $p$ and $q$ lies in the interior of $K_R$, by \eqref{eq_raggio} we have
\[
 d_\varphi(p,q)\le d_\varphi(p,0)+d_\varphi(0,q)=\Phi(|p|)+\Phi(|q|)<2\Phi(R).
\]
Assume now that $|p|=|q|=R$. Since the metric is radial, we may suppose that $p=(-R,0)$ and $q=(q_1,q_2)$ with $q_2\ge0$. Given $\eta\in(0,R/2)$, set $P_\eta \ceq (0,\eta)$. For $z\in\{p,q\}$, we parametrize the segment joining $P_\eta$ to $z$ by
\[
 \gamma_z(t)\ceq \frac tR z+\left(1-\frac tR\right) P_\eta,
 \qquad 0\le t\le R.
\]
Since $\langle p,P_\eta\rangle=0$ and $\langle q,P_\eta\rangle=\eta q_2\ge0$, we have
\[
 \begin{aligned}
 |\dot\gamma_q|^2
 &=\frac{|q-P_\eta|^2}{R^2}
 =1+\frac{\eta^2-2\eta q_2}{R^2}\le 1+\frac{\eta^2}{R^2}
 =|\dot\gamma_p|^2,\\
 |\gamma_q(t)|^2
 &=t^2+\eta^2\left(1-\frac tR\right)^2
   +2\frac tR\left(1-\frac tR\right)\eta q_2\ge|\gamma_p(t)|^2.
 \end{aligned}
\]
Since both segments are contained in $K_R$ and $\bar\varphi$ is decreasing on $[0,R]$, we deduce
\[
 L_\varphi(\gamma_q)=\int_0^R\bar\varphi(|\gamma_q|)|\dot\gamma_q| \,dt
 \le\int_0^R\bar\varphi(|\gamma_p|)|\dot\gamma_p| \,dt=L_\varphi(\gamma_p).
\]
Hence, joining $p$ to $q$ through $P_\eta$ yields
\begin{equation}\label{eq_spezz}
 d_\varphi(p,q)\le L_\varphi(\gamma_p)+L_\varphi(\gamma_q)\le2L_\varphi(\gamma_p).
\end{equation}
Thus, it is enough to show that $L_\varphi(\gamma_p)<\Phi(R)$ when $\eta$ is small enough. Let
\[
 \kappa(t)\ceq |\gamma_p(t)|=\sqrt{t^2+\eta^2\left(1-\frac{t}{R}\right)^2},
 \qquad S_\eta \ceq \int_0^R [\bar\varphi(t)-\bar\varphi(\kappa(t))] \,dt.
\]
Since $\sqrt{1+x}\le1+x/2$ for $x\ge0$ and $\bar\varphi\le1$, we obtain
\begin{equation}\label{eq_confronto}
\begin{split}
   L_\varphi(\gamma_p)-\Phi(R) & =\sqrt{1+\frac{\eta^2}{R^2}}\int_0^R\bar\varphi(\kappa(t)) \,dt - \int_0^R\bar\varphi(t) \,dt\\
   & \leq \int_0^R [\bar\varphi(\kappa(t))-\bar\varphi(t)] \,dt + \frac{\eta^2}{2R^2}\int_0^R\bar\varphi(\kappa(t)) \,dt\\
   &\le\frac{\eta^2}{2R}-S_\eta.
\end{split}
\end{equation}
Since $t\le\kappa(t)\le R$, we have that the integrand defining $S_\eta$ is nonnegative. Choosing $\eta \le t\le R/2$, we have 
\[
1-\frac{t}{R} \ge \frac{1}{2} \qquad \text{and} \qquad \kappa(t)\le t+\eta \left(1-\frac{t}{R}\right)\le t+\eta \le 2t.
\]
Therefore,
\[
 \kappa(t)-t=\frac{\kappa(t)^2-t^2}{\kappa(t)+t}
 =\frac{\eta^2(1-t/R)^2}{\kappa(t)+t}
 \ge\frac{\eta^2/4}{3t}=\frac{\eta^2}{12t}.
\]
Since $0<\ell(\kappa(t))\le\ell(t)$, we infer
\[
 \bar\varphi(t)-\bar\varphi(\kappa(t))=\frac{\kappa(t)}{\ell(\kappa(t))}-\frac{t}{\ell(t)}
 \ge\frac{\kappa(t)-t}{\ell(t)}\ge\frac{\eta^2}{12t\ell(t)}.
\]
Hence, recalling that $(\ln\ell(t))'=-1/(t\ell(t))$,
\[
 S_\eta\ge\frac{\eta^2}{12}\int_\eta^{R/2}\frac{1}{t\ell(t)} \,dt
 =\frac{\eta^2}{12}\left[-\ln\ell(t)\right]_\eta^{R/2}
 =\frac{\eta^2}{12}\ln\frac{\ell(\eta)}{\ell(R/2)}.
\]
Combining the above estimate with \eqref{eq_confronto} yields
\[
 L_\varphi(\gamma_p)-\Phi(R)\le \eta^2\left(\frac1{2R}
 -\frac1{12}\ln\frac{\ell(\eta)}{\ell(R/2)}\right).
\]
Since $\ell(\eta)\xrightarrow[\eta \to 0]{}+\infty$, we can choose $\eta$ sufficiently small so that $\ell(\eta)>e^{6/R}\ell(R/2)$. Consequently, $L_\varphi(\gamma_p)<\Phi(R)$ and \eqref{eq_claimstretto} follows from \eqref{eq_spezz}. Finally, since $d_\varphi(x,y)\le|x-y|$, we obtain
\[
 |d_\varphi(p,q)-d_\varphi(p',q')|\le d_\varphi(p,p')+d_\varphi(q,q')\le|p-p'|+|q-q'| \qquad \text{for every $p,q,p',q'\in K_R$.}
\]
Thus, by compactness, the function $(p,q) \mapsto d_\varphi(p,q)$ attains a maximum $M_R$ on $K_R\times K_R$. Therefore, by \eqref{eq_claimstretto}, $\varepsilon_R\ceq 2\Phi(R)-M_R>0$. To conclude, for every $x\in B_{d_\varphi}(0,r)$, set
\[
\pi_R(x) \ceq
\begin{cases}
x & \text{if $|x|\leq R$}\\
\dfrac{R}{|x|}x & \text{if $|x|>R$,}
\end{cases}
\]
so that, by \eqref{eq_raggio},
\[
d_\varphi(x,\pi_R(x)) = \max\{\Phi(|x|)-\Phi(R),0\} \leq r-\Phi(R).
\]
Therefore, for every $x,y \in B_{d_\varphi}(0,r)$, the triangle inequality implies
\[
d_\varphi(x,y)\leq d_\varphi(x,\pi_R(x))+d_\varphi(\pi_R(x),\pi_R(y))+d_\varphi(\pi_R(y),y)\leq 2(r-\Phi(R))+M_R=2r-\ve_R<2r.
\]
Passing to the supremum over $x$ and $y$ concludes the proof.
\end{proof}

\section{A non-radial \texorpdfstring{$C^{1,\alpha}$}{C1a} counterexample}\label{sec_c1a}
In this section, we prove \Cref{teo_intro}. Before doing so, we need some preliminary results. Let us also fix some notation. Choose $\chi\in C_c^\infty(\R;[0,1])$ supported in $[1,4]$ and equal to $1$ on $[2,3]$. Choose an even, $2\pi$-periodic function $\beta\in C^\infty(\R;[0,1])$ such that
\begin{equation*}
\beta(t)=
\begin{cases}
    1 & \text{if $\cos t \geq 0$}\\
    0 & \text{if $\cos t \leq -\dfrac{1}{2}$.}
\end{cases}
\end{equation*}

For every $\rho>0$, $\ve>0$ and a positive odd integer $N$, we define, in polar coordinates $(r,\theta)$ on $\R^2$,
\[
G=G(\rho,\ve,N) \ceq \left( 1+\ve \chi \left( \frac{r}{\rho} \right) \beta(N\theta) \right)dr^2+r^2d\theta^2.
\]
The metric $G$ is smooth, coincides with the standard Euclidean metric $g_E$ on $\{r \leq \rho\} \cup \{ r \geq 4\rho\}$ and satisfies
\begin{equation} \label{eq_bound_G}
g_E \leq G \leq (1+\ve)g_E
\end{equation}
in the sense of quadratic forms.\\
The next lemma gives a strict diameter inequality at radius $8\rho$ by prescribing the metric only on $\{r \leq 4\rho\}$. This freedom outside the disk will allow us to apply the lemma repeatedly without changing the metric on the larger annuli.

\begin{lem} \label{lem_singolaG}
    Let $0<\ve \leq 1/16$ and $N^2\ve \geq 10^4$. Let $g$ be a complete smooth metric on $\R^2$ that coincides with $G(\rho,\ve,N)$ on $\{r<4\rho\}$. Then
    \[
    \diam_{d_g}\!\left(\overline{B_{d_g}(0,8\rho)}\right)<16\rho.
    \]
\end{lem}

\begin{proof}
The triangle inequality gives $\diam_{d_g}\!\left(\overline{B_{d_g}(0,8\rho)}\right)\leq 16\rho$. By the way of contradiction, suppose that equality holds. Since $g$ is complete, the closed ball is compact by Hopf-Rinow theorem (see e.g.~\cite[Chap.~7, Theorem 2.8]{DoCarmo}). In particular, there exist $x,y\in\overline{B_{d_g}(0,8\rho)}$ such that
$d_g(x,y)=16\rho$. Since
\[
16\rho=d_g(x,y)\leq d_g(x,0)+d_g(0,y)\leq 8\rho+8\rho=16\rho,
\]
we also have $d_g(x,0)=d_g(0,y)=8\rho$. Hence, thanks to \cite[Corollary 6.21]{Lee}, there exist minimizing curves from $x$ to $0$ and from $0$ to $y$. Concatenating them, we get a curve joining $x$ and $y$ of length $16\rho=d_g(x,y)$. Therefore, its arclength parameterization $\sigma:[-8\rho,8\rho]\to\R^2$, with $\sigma(0)=0$, is a minimizing geodesic by \cite[Theorem 6.4]{Lee}. In particular, $\sigma$ is smooth at $0$ because $g$ is smooth. Let $\theta_0 \in [0,2\pi)$ be such that $\dot\sigma(0)=(\cos \theta_0, \sin \theta_0)$. Reversing the orientation of $\sigma$ replaces $\theta_0$ by $\theta_0+\pi$ and, since $N$ is odd,
\[
\cos(N(\theta_0+\pi))=-\cos(N\theta_0).
\]
Thus, up to substituting $\theta_0$ with $\theta_0+\pi$, we can assume that $\cos(N\theta_0)\geq 0$. Then, by the definition of $\beta$, we have
\[
\beta(N\theta_0)=1,\qquad \beta'(N\theta_0)=0.
\]
We now show that the image of $\sigma$ starting from $0$ coincides with the radial segment of angle $\theta_0$ up to the radius $3\rho$. On $\{0<r<4\rho\}$, write
\[
g=\Psi(r,\theta) dr^2+r^2 d\theta^2,
\qquad
\Psi(r,\theta) \ceq 1+\ve\chi\left(\frac{r}{\rho}\right)\beta(N\theta).
\]
The Euler-Lagrange equations for the Lagrangian
$\tfrac12(\Psi \dot r^2+r^2\dot\theta^2)$ are
\begin{equation}\label{eq:annulus-geodesic}
\frac{d}{dt}(\Psi \dot r)=\frac12 \partial_r \Psi\dot r^2+r\dot\theta^2,
\qquad
\frac{d}{dt}(r^2\dot\theta) =\frac12 \partial_\theta \Psi \dot r^2.
\end{equation}
For $0\le R\le 3\rho$, let
\[
T(R) \ceq \int_0^R\sqrt{1+\ve\chi\left(\frac{s}{\rho}\right)} \,ds.
\]
Thus, $T(R)$ is the length of the radial segment from $0$ to the radius $R$. Since $T$ is strictly increasing, this segment admits the unit-speed parameterization
\[
\widetilde{\sigma}(t)
   =\left(T^{-1}(t)\cos\theta_0,T^{-1}(t)\sin\theta_0\right),
\qquad 0\le t\le T(3\rho).
\]
For $t>0$, its polar coordinates satisfy $\theta=\theta_0$ and
$\dot r=\Psi^{-1/2}$. Moreover,
\[
\partial_\theta \Psi(r,\theta_0)
   =\varepsilon N\chi\left(\frac{r}{\rho}\right)\beta'(N\theta_0)=0,
\]
so the second equation in \eqref{eq:annulus-geodesic} holds.
Instead, the first one follows from
\[
\frac{d}{dt}(\Psi \dot r)
   =\frac{d}{dt}\sqrt \Psi
   =\frac{\partial_r \Psi \dot r}{2\sqrt \Psi}
   =\frac12 \partial_r \Psi \dot r^2.
\]
Thus, $\widetilde{\sigma}$ is a geodesic. Therefore, since by assumption $g=g_E$ on the Euclidean disk $\{r<\rho\}$, both $\sigma$ and $\widetilde{\sigma}$ coincide with the unit-speed radial segment. Hence, by uniqueness of geodesics, they coincide up to time $T(3\rho)$, which lies in the domain of $\sigma$ because
\[
T(3\rho)\le 3\rho\sqrt{1+\varepsilon}<4\rho<8\rho.
\]
Since $\chi=1$ on $[2,3]$, the subarc of $\sigma$ between radii $2\rho$
and $3\rho$ has length
\begin{equation}\label{eq:radial-cost}
L_g\!\left(\sigma|_{[T(2\rho),T(3\rho)]}\right)
   =T(3\rho)-T(2\rho)
   =\rho \sqrt{1+\varepsilon}
   \ge \rho \left(1+\frac{\varepsilon}{3}\right),
\end{equation}
where the last inequality follows from $0<\varepsilon\le1/16$. We now construct a shorter path with the same endpoints, finding a contradiction and therefore concluding the proof. Choose $\theta_1 \in \R$ such that $N\theta_1\in(2\mathbb Z+1)\pi$ and $|\theta_1-\theta_0|\le\pi/N$. Consider the curve $\gamma:[2\rho,3\rho] \to \R^2$, $\gamma(r)=(r \cos \theta(r),r \sin \theta(r))$, where $\theta(r)$ is defined by
\[
\theta(r) \ceq
\begin{cases}
\theta_0+\dfrac{4(\theta_1-\theta_0)}{\rho}(r-2\rho) & \text{if $2\rho\leq r\leq 2\rho+\dfrac{\rho}{4}$}\\
\theta_1 & \text{if $2\rho+\dfrac{\rho}{4}\leq r \leq 3\rho-\dfrac{\rho}{4}$}\\
\theta_1-\dfrac{4(\theta_1-\theta_0)}{\rho}
\left(r-\dfrac{11\rho}{4}\right) & \text{if  $3\rho-\dfrac{\rho}{4}\leq r\leq 3\rho$.}
\end{cases}
\]
The length of $\gamma$ on the middle interval is $\rho-2\frac{\rho}{4}=\frac{\rho}{2}$ because $\beta(N\theta_1)=0$. On the other hand, on the first and last intervals, $\abs{\theta'}=\frac{4\abs*{\theta_1-\theta_0}}{\rho}$, so the total length of $\gamma$ is at most
\begin{align*}
L_g(\gamma) \leq \frac{\rho}{2}+2\frac{\rho}{4}\sqrt{1+\varepsilon+9\rho^2\frac{16\abs*{\theta_1-\theta_0}^2}{\rho^2}}
&\le \rho\left(1+\frac\varepsilon4+\frac{36\pi^2}{N^2}\right)\le \rho\left[1+\varepsilon\left(\frac14+\frac{36\pi^2}{10^4}\right)\right]
<\rho\left(1+\frac{\ve}{3}\right),
\end{align*}
where we used $r\le 3\rho$ for the first inequality and $N^2\varepsilon\ge10^4$ for the third one. By \eqref{eq:radial-cost}, replacing the corresponding subarc of $\sigma$ by $\gamma$ produces a path from $x$ to $y$ of length strictly less than $16\rho=d_g(x,y)$. This contradiction proves the lemma.
\end{proof}

\subsection{Construction of the metric} \label{subsec_construction}
In this subsection, we construct the metric $g$ of \Cref{teo_intro} and we prove that it is complete, continuous, and satisfies \eqref{eq_diamintro}.
For $k\ge1$, set
\[
\rho_k\ceq 32^{-k},\qquad R_k\ceq 8\rho_k.
\]
Let
\[
g_0\ceq g_E,\qquad \mu_0\ceq\frac{1}{16}.
\]
Suppose that $g_{k-1}$ and $0<\mu_{k-1}\le 1/16$ have been chosen. Choose a positive odd integer $N_k$ so large that, setting
\[
\delta_k\ceq\frac{\rho_k}{N_k},\qquad
\Lambda_k\ceq\ln\frac{e}{\delta_k},\qquad
\ve_k\ceq\delta_k^2 \Lambda_k,
\]
we have
\[
\ve_k\le \mu_{k-1},
\qquad
N_k^2\ve_k\ge10^4.
\]
Such a choice is always possible since, for fixed $\rho=\rho_k$, $\delta=\rho/N$ and $\ve=\delta^2\ln(e/\delta)$ one has
\[
\ve=\frac{\rho^2}{N^2} \ln\left( \frac{eN}{\rho} \right) \xrightarrow[N \to +\infty]{}0, \qquad N^2\ve=\rho^2 \ln\left( \frac{eN}{\rho} \right)  \xrightarrow[N \to +\infty]{} +\infty.
\]
Define
\[
Q_k\ceq G(\rho_k,\ve_k,N_k)-g_E,
\qquad
g_k\ceq g_{k-1}+Q_k.
\]
Each $Q_k$ is smooth, supported in the annulus
\[
A_k\ceq\left\{x\in\R^2:\rho_k\le |x|\le 4\rho_k\right\}
\]
and satisfies $0\le Q_k\le\ve_k g_E$ as quadratic forms thanks to \eqref{eq_bound_G}. Since $4\rho_{k+1}<\rho_k$, the annuli $\{A_k\}_{k \in \mathbb{N}}$ are pairwise disjoint. Thus, at any point at most one among $Q_1,\ldots,Q_k$ is nonzero. It follows that, for every $k \in \mathbb{N}$, $g_k$ is a smooth metric satisfying
\begin{equation} \label{eq_bounds_hk}
g_E\le g_k\le\frac{17}{16}g_E.
\end{equation}
In particular, $g_k$ is complete. For every $j<k$, the annulus $A_j$ lies outside the disk $\{|x|<4\rho_k\}$. Consequently, $g_k$ agrees with $G(\rho_k,\ve_k,N_k)$ on this disk, and \Cref{lem_singolaG} gives
\[
D_k\ceq
\diam_{d_{g_k}}\!\!\left(
  \overline{B_{d_{g_k}}(0,R_k)}\right)<2R_k.
\]
Furthermore, $D_k>0$ because \eqref{eq_bounds_hk} implies that $\overline{B_{d_{g_k}}(0,R_k)}$ contains the Euclidean disk of radius $\sqrt{\frac{16}{17}}R_k$. We may therefore set
\[
\mu_k\ceq\min\left\{
  \mu_{k-1},\,
  \frac12\left[\left(\frac{2R_k}{D_k}\right)^2-1\right]
\right\}.
\]
Since $0<D_k<2R_k$, the above choice gives $0<\mu_k\le \mu_{k-1}$ and
\[
1+\mu_k \leq
\frac12\left[
1+\left(\frac{2R_k}{D_k}\right)^2
\right] < \left(\frac{2R_k}{D_k}\right)^2,
\]
that is,
\[
\sqrt{1+\mu_k}\,D_k<2R_k.
\]
This completes the induction. Now, we define
\[
g\ceq g_E+\sum_{k=1}^{\infty}Q_k.
\]
The sum is well defined pointwise because the supports are disjoint. For every $m \geq 1$, the disjointness also gives
\[
0\le g-g_m\le
\left(\sup_{j>m}\ve_j\right)g_E.
\]
Indeed, at each point $g-g_m=\sum_{k=m+1}^\infty Q_k$ is either zero or equal to a single $Q_j$ with $j>m$, so it is enough to recall \eqref{eq_bound_G}. Since $\delta_j\le \rho_j \to 0$ as $j \to \infty$, we have $\ve_j=\delta_j^2\ln(e/\delta_j) \to 0$. Hence, $g_m\to g$ uniformly and, since every $g_m$ is smooth, we deduce that $g$ is continuous. Recalling \eqref{eq_bounds_hk} and passing to the limit, we also obtain
\[
g_E\le g\le\frac{17}{16}g_E
\]
in the sense of quadratic forms. This implies that $g$ is complete. Finally, fix $k\ge1$. For every $j>k$, one has $\ve_j\le \mu_{j-1}\le \mu_k$, so that
\[
0\le g-g_k\le \mu_k g_E\le \mu_k g_k.
\]
It follows that $d_{g_k} \leq d_g \leq \sqrt{1+\mu_k}\,d_{g_k}$. In
particular, $\overline{B_{d_g}(0,R_k)}$ is contained in
$\overline{B_{d_{g_k}}\!(0,R_k)}$, and hence
\[
\diam_{d_g}\!\left(\overline {B_{d_g}(0,R_k)}\right)
\le\sqrt{1+\mu_k}\,D_k<2R_k.
\]
Since $R_k \to 0$ as $k \to \infty$, by \Cref{lem_aux} we get, for every $R>0$,
   \[
        \diam_{d_g}(B_{d_g}(0,R))= \diam_{d_g}\!\left(\overline{B_{d_g}(0,R)}\right)<2R.
        \]

\subsection{Regularity of the metric}\label{subsec_regularity}
In this subsection, we prove that $g$ is of class $C^{1,\alpha}$ for every $0<\alpha<1$, but not $C^{1,1}$. Then \Cref{teo_intro} follows.

\begin{lem} \label{lem_log_Lip}
The metric $g$ introduced in \Cref{subsec_construction} is of class $C^1$ on $\R^2$, and its first
derivatives are $\log$-Lipschitz, i.e., there exists a constant
$C>0$ such that
\[
    |Dg(x)-Dg(y)|
    \le C |x-y|\ln\left(\frac{e}{|x-y|}\right)
    \qquad \text{for every $x,y \in \R^2$ such that $0<|x-y|\le 1$.}
\]
In particular, $g$ is of class $C^{1,\alpha}$ on $\R^2$ for every
$0<\alpha<1$.
\end{lem}

\begin{proof}

Fix $k \in \mathbb{N} \setminus \{0\}$ and write $\rho=\rho_k$, $N=N_k$ and $\varepsilon=\varepsilon_k$.
Let $e_r=(\cos\theta,\sin\theta)$ and
$e_\theta=(-\sin\theta,\cos\theta)$. Since $g_E=dr^2+r^2\,d\theta^2$ and
$dr=\cos\theta\,dx_1+\sin\theta\,dx_2$, for each $i,j \in \{1,2\}$, the Cartesian coefficient
$f_{ij} = (Q_k)_{ij}$ in polar coordinates is
\[
    f_{ij}(r,\theta)=\varepsilon \chi\left(\frac{r}{\rho}\right)c_{ij}(\theta),
    \qquad
    c_{ij}(\theta) \ceq \beta(N\theta)\xi_{ij}(\theta),
\]
where $\xi_{ij}(\theta) \ceq (e_r)_i(e_r)_j$. Fix $i,j \in \{1,2\}$ and set $f=f_{ij}$, $c=c_{ij}$ and $\xi=\xi_{ij}$. The function $\xi$ and its first two
derivatives are bounded independently of $k$. Differentiating $c$ gives
\[\begin{split}
    c'(\theta) & = N\beta'(N\theta)\xi(\theta)+\beta(N\theta)\xi'(\theta),\\
    c''(\theta) & = N^2\beta''(N\theta)\xi(\theta)
           +2N\beta'(N\theta)\xi'(\theta)+\beta(N\theta)\xi''(\theta).
\end{split}\]
Thus, there exists a constant $C>0$ independent of $k$ such that $|c|\le C$, $|c'|\le CN$ and $|c''|\le CN^2$. To compute the derivatives of $f$, set $u(r)=\chi(r/\rho)$. Then
\[
    u'(r)=\frac{1}{\rho}\chi'\left(\frac{r}{\rho}\right),
    \qquad
    u''(r)=\frac{1}{\rho^2}\chi''\left(\frac{r}{\rho}\right).
\]
Therefore, denoting by $Df=\partial_{x_1}f \,dx_1 + \partial_{x_2}f\,dx_2$, we have
\[
    Df(e_r) = \partial_r f = \varepsilon u'c,
    \qquad
    Df(e_\theta)=\frac{1}{r} \partial_\theta f=\varepsilon\frac{u}{r}c'.
\]
Hence, if $D^2 f$ is the Hessian of $f$, we deduce
\[\begin{split}
    D^2f(e_r,e_r) & =\partial_r(Df(e_r))=\varepsilon u''c,\\
    D^2f(e_r,e_\theta) & =\partial_r(Df(e_\theta))=\varepsilon\left(\frac{u'}{r}-\frac{u}{r^2}\right)c',\\
    D^2f(e_\theta,e_\theta) & =\frac1r\partial_\theta\left(Df(e_\theta)\right) - Df\left(\frac1r \partial_\theta e_\theta\right) =\varepsilon\left(\frac{u}{r^2}c''+\frac{u'}{r}c\right).
\end{split}\]
Thus, since on the support of $f$ we have $r\ge \rho$, substituting the bounds for
$c,c',c''$ and using $N\ge1$ yields
\[
    |Df|\le C\varepsilon\frac{N}{\rho},
    \qquad
    |D^2f|\le C\varepsilon\frac{N^2}{\rho^2}.
\]
These bounds hold for every coefficient $f_{ij}$, so, recalling that $\delta_k=\rho_k/N_k$ and
$\varepsilon_k=\delta_k^2\Lambda_k$, we deduce
\[
    \|DQ_k\|_\infty\le C\delta_k \Lambda_k,
    \qquad
    \|D^2Q_k\|_\infty\le C \Lambda_k.
\]
Since the annuli are pairwise disjoint, for every $m<j$ we have
\[
    \|Dg_m-Dg_j\|_\infty
    \le \sup_{m<k\le j}\|DQ_k\|_\infty
    \le C\sup_{k>m}\delta_k \Lambda_k.
\]
As $\delta_k\to 0$, we have $\delta_k \Lambda_k\to 0$. Thus, $\{Dg_m\}_{m \in \mathbb{N}}$
converges uniformly on $\R^2$. Since $g_m\to g$ uniformly
as well, it follows that $g\in C^1(\R^2)$ and
\[
    Dg=\sum_{k=1}^{\infty} DQ_k.
\]
Fix $x,y\in\R^2$ with $d \ceq |x-y|\in(0,1]$. For each $k \in \mathbb{N} \setminus \{0\}$,
the derivative estimates above give
\[
    |DQ_k(x)-DQ_k(y)|
    \le \min\{2\|DQ_k\|_\infty, \, d\|D^2Q_k\|_\infty\}
    \le 2C\min\{\delta_k,d\}\Lambda_k.
\]
If $d\le\delta_k$, then $\Lambda_k\le\ln(e/d)$. If instead $\delta_k<d$,
the monotonicity of $s\mapsto s\ln(e/s)$ on $(0,1]$ gives
$\delta_k \Lambda_k\le d\ln(e/d)$. Therefore, in both cases
\[
    |DQ_k(x)-DQ_k(y)|\le 2C d\ln\left(\frac{e}{d}\right).
\]
Finally, since at most one annulus contains $x$ and at most one contains $y$, at most two indices contribute to
$Dg(x)-Dg(y)$. Consequently, summing the preceding estimate over these indices
proves the desired $\log$-Lipschitz bound.\\
To prove the final assertion, observe that, for every $0<\alpha<1$, there exists a constant $C_\alpha>0$ such that
\[
    d\ln\left(\frac{e}{d}\right)\le C_\alpha d^\alpha
    \qquad\text{for }0<d\le1.
\]
If instead $|x-y|>1$, the same H\"older estimate follows from the boundedness
of $Dg$. In conclusion, $g\in C^{1,\alpha}(\R^2)$ for every
$0<\alpha<1$.
\end{proof}

We are left to prove that $g$ is not of class $C^{1,1}$. Actually, this is not possible due to \cite[Theorem 1.1]{diametri}. However, we provide an independent proof for the sake of completeness. Precisely, we prove the following stronger property.
\begin{lem} \label{lem_no_Lip}
    If $g$ is the metric introduced in \Cref{subsec_construction}, then $g \notin C^{1,1}(U)$ for every $U \subseteq \R^2$ open neighborhood of the origin.
\end{lem}
\begin{proof}
    Consider $f \ceq (g-g_E)_{11}+(g-g_E)_{22}$. By way of contradiction, assume that $g \in C^{1,1}(B)$ for some open ball $B \subseteq \R^2$ centered at the origin. In particular, also $f \in C^{1,1}(B)$, that is, $Df$ is $M$-Lipschitz on $B$ for some constant $M>0$. In Cartesian coordinates, define
    \[
    z_k \ceq \frac{5}{2}\rho_k(1,0), \qquad w_k \ceq \frac{5}{2}\rho_k \! \left(\cos\left(\frac{\pi}{N_k}\right), \, \sin\left(\frac{\pi}{N_k}\right)\right).
    \]
    For $k$ sufficiently large, both $z_k,w_k \in B$. Observe that
    \[
    f(r,\theta)=\sum_{k=1}^\infty \varepsilon_k\chi\left(\frac r{\rho_k}\right)\beta(N_k\theta),
    \]
    so that 
    \[
    f(z_k)=\ve_k,\qquad Df(z_k)=0,\qquad f(w_k)=0, \qquad |z_k-w_k| \leq \frac{5\pi}{2}\delta_k.
    \]
    Hence, the Taylor formula with integral remainder implies 
    \[
    \Lambda_k =\frac{\ve_k}{\delta_k^2}=\frac{|f(z_k)-f(w_k)|}{\delta_k^2} = \frac{1}{\delta_k^2} \abs*{\int_0^1 Df(z_k+t(w_k-z_k))(w_k-z_k)\,dt} \leq \frac{M|z_k-w_k|^2}{2\delta_k^2}\leq \frac{25 \pi^2}{8}M,
    \]
    but this is in contradiction with the fact that $\Lambda_k \to +\infty$ as $k \to \infty$.
\end{proof}
The combination of the previous results immediately provides the proof of \Cref{teo_intro}.
\begin{proof}[Proof of \Cref{teo_intro}]
It is a direct consequence of the construction of \Cref{subsec_construction}, \Cref{lem_log_Lip} and \Cref{lem_no_Lip}.
\end{proof}

\bibliographystyle{acm}
\bibliography{sharpdiam}

\end{document}